\documentclass[a4paper,12pt]{amsart}
\usepackage{amsmath}    
\usepackage{amssymb}    
\usepackage{amsthm}   
\usepackage{geometry}   
\usepackage{graphicx}   
\usepackage{booktabs}   
\usepackage{hyperref}
\usepackage{cleveref}

\newtheorem{lem}{Lemma}[section]%
\newtheorem{theorem}[lem]{Theorem}%
\newtheorem{cor}[lem]{Corollary}%
\newtheorem{prob}{Problem}%
\newtheorem{que}[prob]{Question}%
\newtheorem{prop}[lem]{Proposition}%
\newtheorem{rem}[lem]{Remark}%

\def\Orb{{\rm Orb}}
\def\ZZ{\mathbb{Z}}
\def\Cay{\hbox{\rm Cay }}
\def\FF{{\hbox{\sf F\kern-.43emF}}}

\title{Cyclic Hamiltonian Cycle Decomposition of Carousel Tournament}
\author{Yongju Peng\textsuperscript{$\ddagger$}}
\thanks{$\ddagger$ School of Mathematics, Center for Applied Mathematics of Guangxi, Guangxi University, Nanning 530004, P. R. China.
	\texttt{18824484750@163.com}}

\author{Guang Li\textsuperscript{$\dagger$}}
\thanks{$\dagger$ School of Mathematics and Statistics, Shandong University of Technology, Zibo 255100, P. R. China.
	\texttt{lig@sdut.edu.cn}}

\author{Hongci Liao\textsuperscript{$*$}}
\thanks{$*$ School of Science, Xihua University, Chengdu 610039, P. R. China
	\texttt{hcliao@xhu.edu.cn}}

\author{Huye Chen \textsuperscript{$\ddagger$}}
\thanks{$\ddagger$ School of Mathematics, Center for Applied Mathematics of Guangxi, Guangxi University, Nanning 530004, P. R. China.
	\texttt{chenhy280@gxu.edu.cn}}

\makeatletter
\def\@@and{}
\makeatother

\makeatletter
\def\@setauthors{%
	\begingroup
	\trivlist
	\centering\footnotesize \@topsep30\p@\relax
	\advance\@topsep by -\baselineskip
	\item\relax
	\andify\authors
	\authors
	\endtrivlist
	\endgroup
}
\makeatother

\begin{document}

\maketitle

\begin{abstract}
We study cyclic Hamilton cycle decompositions of carousel tournaments. Let $R_n$ denote the carousel tournament of odd order $n$. For primes $p,q$ and an integer $\alpha\geq2$, we prove that $R_{pq^{\alpha}}$ has a cyclic Hamilton cycle decomposition when $q\geq 3$ and $p\geq 28q^\alpha+1$. We also prove that $R_{5p}$ has such a decomposition for every prime $p>5$, and that $R_{3p}$ has one for all sufficiently large primes $p$. Combining the $5p$ case with the result of Liao et al., we obtain a cyclic Hamilton cycle decomposition of $R_{pq}$ for all primes $q>p\geq 5$.
\end{abstract}

\section{introduction}
Let $\Gamma$ be a finite simple graph. Denote $V(\Gamma)$ and $E(\Gamma)$ by the set of vertex and edge of the graph $\Gamma$, respectively. A set $\mathcal{C}$ of Hamilton cycles of $\Gamma$ is called a Hamilton cycle decomposition if the edge sets of the cycles in $\mathcal{C}$ form a partition of $E(\Gamma)$. Note that a graph with a Hamilton cycle decomposition must be regular of even degree. The study of this problem goes back to Walecki in the nineteenth century. His construction gives a Hamilton cycle decomposition of $K_n$ when $n$ is odd, and of $K_n-I$ when $n$ is even, where $I$ is a $1$-factor of $K_n$. For a description of this construction, see Alspach \cite{Alspach08}. Hamilton cycle decompositions have also been studied for complete multipartite graphs, graph products and other regular graphs. We refer to \cite{Alspach90} for a survey.

Let $V(\Gamma)=\ZZ_n$. A Hamilton cycle decomposition $\mathcal{C}$ of a graph $\Gamma$ is called \emph{cyclic} if $C+1\in\mathcal{C}$, where $C+1:=(a_0+1,a_1+1,\cdots,a_{n-1}+1)$ for every cycle $C=(a_0,a_1,\cdots,a_{n-1})$. A graph may have a Hamilton cycle decomposition but no cyclic Hamilton cycle decomposition. In \cite{Buratti-Del}, Buratti and Del~Fra proved that, for odd $n\geq 3$, the complete graph $K_n$ has a cyclic Hamilton cycle decomposition if and only if $n\neq 15$ and $n\neq q^\alpha$, where $q$ is an odd prime and $\alpha$ is an integer with $\alpha\geq2$.
In 2008, Jordon and Morris\cite{Jordon-Morris} determined when the undirected graph $K_n-I$ has a cyclic Hamilton cycle decomposition. Buratti and Merola\cite{Buratti-Merola}
studied Hamilton cycle decomposition which are both cyclic and symmetric. Schroeder \cite{Schroeder} considered more general symmetries. More recently, Akinola and Schroeder \cite{Akinola-Schroeder} determined when a complete multipartite graph has a cyclic Hamilton cycle decomposition with the required symmetry.

We use Cayley graphs and Cayley digraphs to describe cyclic decompositions.
Let $G$ be a finite group with identity $e$, and let $S\subseteq G\setminus\{e\}$.
 The Cayley digraph $\overrightarrow{\Cay}(G,S)$ has vertex set $G$ and an arc from $x$ to $y$ if and only if $yx^{-1}\in S$. When $S=S^{-1}$, we also define the undirected Cayley graph $\Cay(G,S)$, with vertex set $G$ and an edge $\{x,y\}$ if and only if $yx^{-1}\in S$. The set $S$ is called the connection set in either case. For $G=\ZZ_n$, we use additive notation. In the undirected case, the condition $S=S^{-1}$ becomes $S=-S$.

A \emph{tournament} is obtained by assigning a direction to each edge of a complete graph. It is called  \emph{regular} if all vertices have the same indegree and outdegree. Thus, a regular tournament has odd order $n$, and every vertex has indegree and outdegree $\frac{n-1}{2}$. 
For an odd integer $n\geq 3$, the \emph{carousel tournament} $R_n$  is defined by $R_n=\overrightarrow{\Cay}(\ZZ_n,\{1,2,\cdots,\frac{n-1}{2}\}).$
Since carousel tournaments are regular, their Hamilton cycle decomposition problem is a special cases of the same problem for regular tournaments.
Kelly conjectured that every regular tournament has a Hamilton cycle decomposition. K$\ddot{u}$hn, Osthus and Treglown \cite{Kuhn-Osthus-Treglown} proved an approximate version in 2010, and K$\ddot{u}$hn and Osthus \cite{Kuhn-Osthus} proved the conjecture for all sufficiently large regular tournaments in 2013. Our aim is to find Hamilton cycle decompositions of $R_n$ that are invariant under translation by $1$ in $\ZZ_n$. The prescribed arc directions and this translation symmetry must be satisfied simultaneously.

The study of cyclic Hamilton cycle decompositions of carousel tournaments is naturally motivated by the corresponding undirected problem. Forgetting the arc directions in a cyclic Hamilton cycle decomposition of $R_n$ gives a cyclic Hamilton cycle decomposition of $K_n$. Thus, the known obstruction in the undirected setting also apply to $R_n$. However, an undirected decomposition need not respect the prescribed orientation of $R_n$. It is therefore natural to ask whether the known undirected obstructions are the only obstructions for carousel tournaments. This question motivates our study.

 Buratti and Del~Fra\cite{Buratti-Del} and Jordon and Morris \cite{Jordon-Morris} used paths of the form $P+t$, where $t\in\ZZ_n$, to construct cyclic Hamilton cycle decompositions of $K_n$ and $K_n-I$, respectively.
Building on these path constructions, Akinola and Schroeder \cite{Akinola-Schroeder} formulate the undirected method in terms of \emph{base paths} and \emph{sufficient set}. Directed path constructions were already used by Jordon and Morris \cite{Jordon-Morris-09} for the complete symmetric digraph and for the complete symmetric digraph minus a $1$-factor.

The result of Buratti and Del Fra \cite{Buratti-Del} implies that $R_{15}$ and $R_{q^\alpha}$, for an odd prime $q$ and an integer $\alpha\geq 2$, has no cyclic Hamilton cycle decomposition. Liao et al.~\cite{liao} prove existence for order $pq$, where $p$ and $q$ are distinct primes at least $7$. 
We extend these results to $R_{5p}$ for every prime $p>5$, to $R_{3p}$ for all sufficiently large primes $p$, and to $R_{pq^\alpha}$ with $\alpha\geq 2$ under the conditions stated below.
We construct directed sufficient sets for carousel tournaments of order $p$, $5p$, $3p$ and $pq^\alpha$ in theorems \ref{p}, \ref{5p}, \ref{3psmall}, \ref{pqa}. By Proposition~\ref{t}, these constructions yield the following main results.

 \begin{theorem}
Let $p$ and $q$ be odd primes, let $\alpha$ be a positive integer and let $\epsilon(p)$ denote the least positive primitive root modulo $p$. Then the following statements hold.
\begin{enumerate}
  \item[(1)] If $\alpha\geq 1$, then $R_{p^\alpha}$ has a cyclic Hamilton cycle decomposition if and only if $\alpha=1.$
  \item[(2)] If $p>5$, then $R_{5p}$ has a cyclic Hamilton cycle decomposition.
  \item[(3)] If $p>12\epsilon(p)^2$, then $R_{3p}$ has a cyclic Hamilton cycle decomposition. In particular, $R_{3p}$ has such decomposition for all sufficiently large prime $p$.
  \item[(4)] If $\alpha\geq2$ is an integer, $q\geq3$ and $p\geq 28q^\alpha+1$, then $R_{pq^\alpha}$ has a cyclic Hamilton cycle decomposition.
\end{enumerate}
\end{theorem}
Liao et al.\cite{liao} proved that $R_{pq}$ has a cyclic Hamilton cycle decomposition for primes $q>p\geq7$. Combining their result with part (2) gives the following corollary.
\begin{cor}
Let $p,q$ be primes with $q>p\geq5$. Then
the carousel tournament $R_{pq}$ has a cyclic Hamilton cycle decomposition.
\end{cor}
Our results lead to the following question.
\begin{que}
Let $n\geq3$ be an odd integer such that $n\neq 15$ and $n\neq \ell^k$ for any prime $\ell$ and integer $k\geq2$. Does erery $R_n$ have a cyclic Hamilton cycle decomposition?
\end{que}
This paper is organized as follows. In Section 2, we define directed base paths and directed sufficient sets, state the corresponding criterion, and give the lemmas used in our construction. In Section 3, we recall the prime-order case and the known nonexistence results for $R_{15}$ and $R_{\ell^\beta}$, where $\ell$ is an odd prime and $\beta\geq2$. In Section 4, we prove our results for $R_{5p}$ and $R_{3p}$. In Section 5, we prove our result for $R_{pq^\alpha}$ with $\alpha\geq2$.

\section{preliminaries}
Let $X=\overrightarrow{\Cay}(\ZZ_n,S)$ be a Cayley digraph, where $n\geq 3$ and $S\subseteq \ZZ_n\setminus\{0\}$.
For an integer $a$ and a positive integer $m$, let $[a]_m$ be the unique integer satisfying $0\leq [a]_m<m$ and $[a]_m\equiv a\pmod m$. We identify the elements of $\ZZ_n$ with $0,1,2,\cdots,n-1$.
For an integer $m\geq2$, let $\ZZ_m^{\times}=\{a\in\{1,2,\cdots,m\}\mid (a,m)=1\}.$
 This is the group of units of $\ZZ_m$ under multiplication modulo $m$. Write $\phi(m)=|\ZZ_m^\times|$. For $a\in\ZZ_m^\times$, its multiplication order $ord_m(a)$ is the least positive integer $k$ such that $a^k\equiv 1\pmod m.$ If $q$ is an odd prime and $\alpha\geq1$ is an integer, then $\ZZ_{q^\alpha}^\times$ is cyclic of order $\phi(q^\alpha)=q^{\alpha-1}(q-1).$
 A generator $h$ of this group is called a \emph{primitive root} module $q^{\alpha}$. Thus $ord_{q^\alpha}(h)=\phi(q^{\alpha})$, when $h$ is a primitive root module $q^\alpha.$

 For a directed Hamilton cycle $C$ of $X$, define its \emph{orbit} by
 $$\Orb(C):=\{C+t\mid t
\in\ZZ_n\}.$$
Let $P=(a_0,a_1,\cdots, a_{d})$ be a direccted path in $X$. Define its \emph{difference set} by
$$\partial P:=\{a_i-a_{i-1}\mid 1\leq i\leq d\}.$$
 We call $P$ a \emph{directed base path} if $a_0=0$, $d$ is a positive divisor of $n$, and the following conditions hold:

\begin{enumerate}
  \item $\{[a_i]_d\mid 0\leq i<d\}=\ZZ_d$,
  \item $|\partial P|=d$,
  \item $(a_d,n)=d$.
\end{enumerate}

Let $\mathcal{P}$ be a set of directed base paths of $X$, and let $B=\bigcup_{P\in\mathcal{P}}\partial P$.
 We call $\mathcal{P}$ \emph{valid} if $\partial P\cap \partial Q=\emptyset$ for any distinct $P,Q\in\mathcal{P}$. A valid set $\mathcal{P}$ is called a \emph{directed sufficient set} of base paths, if $\{s\in S\mid (s,n)\neq1\}\subseteq B$.
Thus a directed sufficient set covers every nonunit in $S$, and it may also cover some units. Here, a unit is an element $u\in\ZZ_n$ with $(u,n)=1$. A valid set is called \emph{complete} if $B=S$.

For the undirected sufficient set formulation, see Akinola and Schroeder \cite[Lemma 2.6]{Akinola-Schroeder}.
We state the following criterion in terms of directed base paths and directed sufficient sets. It is based on the directed path properties in \cite[Lemma 2.1]{Jordon-Morris-09} and the use of unit differences in \cite[p. 787]{Jordon-Morris-09}.
\begin{prop}\label{t}
Let $n\geq 3$ and $S\subseteq \ZZ_n\setminus\{0\}$.
 The digraph $X=\overrightarrow{\Cay}(\ZZ_n,S)$ has a cyclic Hamilton cycles decomposition if and only if it has a directed sufficient set.
\end{prop}

In the remaining of this section, we will give some technical lemmas.
Henceforth, we let $n\geq3$ be an odd integer, $T_n:=\{1,2,\cdots,\frac{n-1}{2}\}$, $R_n:=\overrightarrow{\Cay}(\ZZ_n,T_n)$.
For a directed path $P=(a_0,a_1,\cdots,a_d)$, we define its \emph{ordered difference sequence} by $\Delta(P):=(a_1-a_0,a_2-a_1,\cdots,a_d-a_{d-1})$.
For $B\subseteq T_n$, let
$$
\begin{array}{ll}
D(B)=\{b\in B\mid (b,n)\neq 1\},&
U(B)=\{b\in B\mid (b,n)=1\}.
\end{array}$$
We call these the nonunit and unit differences in $B$, respectively.

\begin{lem}\label{1.1}
Let $d$ be a positive divisor of an odd integer $n$. Let $\rho_1,\rho_2,\cdots,\rho_d$ be integers, and let
$$
\begin{array}{ll}
s_0=0,& s_j=[\sum\limits_{i=1}^j\rho_i]_d\,\,(1\leq j\leq d).
\end{array}$$
Supposet that $\{s_0,s_1,\cdots,s_{d-1}\}=\ZZ_d$ and $s_d=0$.
Let $c$ be an integer with $(c,d)=1$. If distinct integers $\lambda_1,\lambda_2,\cdots,\lambda_d\in T_n$ satisfy
$$
\begin{array}{ll}
\lambda_i\equiv c\rho_i\pmod d\,\,(1\leq i\leq d),& (\sum\limits_{i=1}^d\lambda_i,n)=d,
\end{array}$$
then
$$
\begin{array}{ll}
x_0=0,& x_j=[\sum\limits_{i=1}^j\lambda_i]_n\,\,(1\leq j\leq d)
\end{array}$$
defines a directed base path $P=(x_0,x_1,\cdots,x_d)$ of length $d$ in $R_n$, with $\partial P=\{\lambda_1,\lambda_2,\cdots,\lambda_d\}.$
\end{lem}
\begin{proof}
Since $d\mid n$ and $(c,d)=1$, we have
$x_j\equiv c\sum\limits_{i=1}^j\rho_i\equiv cs_j\pmod d$, where $1\leq j\leq d$. This implies that $\{[x_0]_d,[x_1]_d,\cdots,[x_{d-1}]_d\}=\ZZ_d$, as $\{s_0,s_1,\cdots,s_{d-1}\}=\ZZ_d$.
 Combining the facts that $\partial P=\{\lambda_1,\lambda_2,\cdots,\lambda_d\}$, $|\partial P|=d$ and $(x_d,n)=d$, the result is as desired from the definition of the directed base path.
\end{proof}

\begin{lem}\label{1.2}
Let $r$ be an odd prime, let $\delta$ be a primitive root modulo $r$, and choose $\eta\in\{1,\cdots,r-1\}$. Let $c=[(1-\delta)\eta]_r$, and define
$$
\begin{array}{lll}
\rho_1=\eta,&\rho_2=[-\delta\eta]_r,&\rho_{j+2}=[c\delta^j]_r\,\,(1\leq j\leq r-2).
\end{array}$$
For the partial sums
$s_0=0$ and $s_j=[\sum\limits_{i=1}^j\rho_i]_r$ $(1\leq j\leq r)$, we have $\{s_0,s_1,\cdots,s_{r-1}\}=\ZZ_r$ and $s_r=0$. Moreover, we have $\{\rho_3,\rho_4,\cdots,\rho_r\}=\ZZ_r^\times\setminus\{c\}$. If $r>3$, then $\rho_1\neq\rho_2$ and $\{\rho_1,\rho_2\}\subseteq \{\rho_3,\rho_4,\cdots,\rho_r\}.$
\end{lem}
\begin{proof}
The identity $c\delta^j\equiv \eta\delta^j-\eta\delta^{j+1}\pmod r$
gives $s_1=\eta$ and $s_j=[\eta(1-\delta^{j-1})]_r$, where $2\leq j\leq r$.
Then $\{s_0,s_1,\cdots,s_{r-1}\}=\ZZ_r$ and $s_r=0$. The remaining results are easy to be checked.
\end{proof}

\begin{lem}\label{3.3}
Let $p,q$ be distinct odd primes, with $p\geq 11$, and let $\alpha\geq 1$ be an integer. Let $M\subseteq T_N$ satisfy $|M|\leq \frac{p-1}{2}$, where $N=pq^{\alpha}$. Suppose that $[m_1]_p\neq[m_2]_p$ for every two distinct $m_1,m_2\in M$ and $[m]_p\neq 0$ for every $m\in M$. For each $r\in\{1,2,\cdots,p-1\}$, let $\Lambda_r$ be a subset of $T_N$ satisfying $[\lambda]_p=r$ for every $\lambda\in\Lambda_r$, and $|\Lambda_r|\geq 2$.
Suppose also that $[\lambda_1]_q\neq[\lambda_2]_q$ for any two distinct $\lambda_1,\lambda_2\in\Lambda_r$.
Then there is a directed base path $P$ of length $p$ in $R_N$ such that
$M\subseteq \partial P\subseteq (M\cup\bigcup_{r=1}^{p-1}\Lambda_r)$.
If every element of $M$ is a nonunit modulo $N$ and every element of $\bigcup_{r=1}^{p-1}\Lambda_r$ is a unit module $N$, then $D(\partial P)=M$.
\end{lem}
\begin{proof}
Let $A=\{[w]_p\mid w\in M \},$ where $|A|=|M|\leq \frac{p-1}{2}$.  Choose a primitive root $\delta$ modulo $p$, and set $\eta=[c(1-\delta)^{-1}]_p$, for some $c\in\{1,2,\cdots,p-1\}\setminus A$.
Let $(\rho_1,\rho_2,\cdots,\rho_p)$ be the sequence in Lemma~\ref{1.2} with $r=p$.
Then $A\subseteq\{\rho_3,\rho_4,\cdots,\rho_p\}=\ZZ_p^\times\setminus\{c\}$.
There are distinct integers $a,b,\in\{3,4,\cdots,p\}$ such that
$$\rho_i=\rho_j\Leftrightarrow (i,j)\in\{(1,a),(2,b)\}\,\,(1\leq i<j\leq p).$$
 For each $w\in M$, let $i_w\in\{3,4,\cdots,p\}$ be the unique index such that $\rho_{i_w}=[w]_p$.
 Put $I=\{i_w\mid w\in M\}$ and $\lambda_{i_w}=w$ for every $w\in M$ with $|I|=|M|$.
 For each $(u,v)\in\{(1,a),(2,b)\}$, choose
$$\left\{
  \begin{array}{ll}
    \lambda_u\in\Lambda_{\rho_u}\setminus\{\lambda_v\}, & \hbox{$v\in I$;} \\
    \lambda_u,\lambda_v\in\Lambda_{\rho_u},\,\,\lambda_u\neq\lambda_v & \hbox{$v\notin I$.}
  \end{array}
\right.
$$
These choices are possible since $u\notin I$ and $|\Lambda_{\rho_u}\setminus\{\lambda_v\}|\geq 1$ for every $v\in I$ and $|\Lambda_{\rho_u}|\geq 2$.  At the remaining positions, choose  $\lambda_i\in\Lambda_{\rho_i}$ for every $i\notin I\cup \{1,2,a,b\}$.
Thus $[\lambda_i]_p=[\rho_i]_p$ for any $1\leq i\leq p$ and $|\{\lambda_i\mid 1\leq i\leq p\}|=p$.
If $\sum_{i=1}^p\lambda_i\equiv 0\pmod  q$, then set $K=\{1,2,\cdots,p\}\setminus(I\cup\{1,2,a,b\}).$
Then $|K|\geq p-|M|-4\geq p-\frac{p-1}{2}-4=\frac{p-7}{2}>0$.
Choose $k\in K$ and $z\in\Lambda_{\rho_k}\setminus\{\lambda_k\}$.
Then $z+\sum_{i\neq k}\lambda_i\equiv z-\lambda_k\not\equiv 0\pmod q$.
Recall that
$k\notin I$ and $\rho_k\neq\rho_i$ for any $k\neq i$. Then $z\neq \lambda_i$ when $i\neq k$.
Replace $\lambda_k$ by $z$; all prescribed values and distinctness are preserved. After this change, if needed, the construction and Lemma~\ref{1.2} give
$[\sum_{i=1}^p\lambda_i]_p=[\sum_{i=1}^p\rho_i]_p=0$ and $[\sum_{i=1}^p\lambda_i]_q\neq 0$.
Hence $(\sum_{i=1}^p\lambda_i,pq^\alpha)=p$.
Define $x_0=0$, $x_j=[\sum_{i=1}^j\lambda_i]_N$, where $1\leq j\leq p$. Let $P=(x_0,x_1,\cdots,x_p)$.
By Lemma~\ref{1.1}, applied with $n=N$, $d=p$ and $c=1$, $P$ is a directed base path of length $p$ with
$\partial P=\{\lambda_i\mid 1\leq i\leq p\}$
and $M\subseteq \partial P\subseteq (M\cup\bigcup_{r=1}^{p-1}\Lambda_r)$.
Finally, if $D(M)=M$ and $D(\bigcup_{r=1}^{p-1}\Lambda_r)=\emptyset$, then $D(\partial P)=M$.
\end{proof}
\begin{rem}\label{DP}
Let $P=(x_0,x_1,\cdots,x_d)$ be a directed base path in $R_n$. If $d>1$, then $(x_i-x_{i-1})\not\equiv0\pmod d$ for $1\leq i\leq d$, by the definition of the directed base path.
For $d=1$, we have $\partial P=\{x_1\}$ and $(x_1,n)=1$.

\end{rem}

\section{The case $R_{q^\alpha}$ and $R_{15}$}
The nonexistence results in this section follow from the theorem of Buratti and Del Fra \cite{Buratti-Del} on cyclic Hamilton cycle decompositions of complete graphs. Indeed, ignoring the directions in a cyclic Hamilton cycle decomposition of $R_n$ gives a cyclic Hamilton cycle decomposition of $K_n$. Their theorem therefore give the necessary conditions $n\neq 15$ and $n\neq q^\alpha$ for every odd prime $q$ and integer $\alpha\geq 2$. We record the following consequences for use below.

\begin{theorem}\label{p}
Let $q$ be an odd prime and $\alpha\geq 1$ an integer. The carousel tournament $R_{q^\alpha}$ has a cyclic Hamilton cycle decomposition if and only if $\alpha=1$. Moreover, $R_{15}$ has no cyclic Hamilton cycle decomposition.
\end{theorem}
\begin{proof}
First consider the carousel tournament $R_{q^\alpha}$ with $\alpha=1$.
Let $\mathcal{P}=\{(0,a)\mid a\in T_q\}$. Then $\partial \mathcal{P}=T_q$ and $(a,q)=1$ for every $a\in T_q$. Then $\mathcal{P}$ is a directed sufficient set and gives a cyclic Hamilton cycle decomposition by Proposition~\ref{t}.
For $R_{q^\alpha}$ with $\alpha\geq2$ and $R_{15}$, nonexistence follows from the preceding necessary conditions.
\end{proof}

\section{The case $R_{3p}$ and $R_{5p}$}

In this section, we consider $R_{3p}$ and $R_{5p}$, where $p$ is a prime with $p>3$ and $p>5$, respectively. Their nonunit differences are $D(T_{3p})=\{p\}\cup\{ 3j\mid 1\leq j\leq \frac{p-1}{2}\}$ and $D(T_{5p})=\{p,2p\}\cup\{ 5j\mid 1\leq j\leq \frac{p-1}{2}\}$.
We construct two directed base paths with disjoint difference sets that together contain these nonunits.

\subsection{The case $R_{5p}$}
\begin{theorem}\label{5p}
Let $p>5$ be an odd prime. Then $R_{5p}$ has a cyclic Hamilton cycle decomposition.
\end{theorem}
\begin{proof}
Suppose that $p\geq 11$. Define
$$
Q:=\left\{
  \begin{array}{ll}
    (0,4,4+2p,5+2p,5+3p,7+3p), & \hbox{$p\equiv1\pmod{5}$;} \\
    (0,2p,3p,3p+2,3p+6,3p+9), & \hbox{$p\equiv2\pmod{5}$;} \\
    (0,2p,3p,3p+3,3p+4,3p+6), & \hbox{$p\equiv3\pmod{5}$;} \\
    (0,1,4,8,p+8,3p+8), & \hbox{$p\equiv4\pmod{5}$.}
  \end{array}
\right.
$$
It is easy to check that $Q$ is a directed base path satisfying $\{p,2p\}\subseteq\partial Q\subseteq\{1,2,3,4,p,2p\}$.

We next construct a directed base path of length $p$. Define $L=\frac{p-1}{2}$, $M=\{5j\mid 1\leq j\leq L\}$, $C=\{1,2,3,4\}$ and $T'=T_{5p}\setminus\{C\cup \{p,2p\}\}$.
For $1\leq z\leq p-1$, let $\Lambda_z=\{x\in T'\mid [x]_p=z\}$.
Since $\frac{5p-1}{2}=2p+L$ and $L\geq 5$,
we have
$$\Lambda_{z}=
\begin{cases}
\{p+z,2p+z\},&1\leq z\leq4;\\
\{z,p+z,2p+z\},&5\leq z\leq L;\\
\{z,p+z\},&L<z\leq p-1.
\end{cases}$$
Hence $\Lambda_z\subseteq T'$, $|\Lambda_z|\geq 2$.
For distinct $u,v\in\Lambda_z$, we have $u-v\in\{\pm p,\pm 2p\}$ and $5\nmid p$.
Hence, $[u]_5\neq [v]_5$.
For every $1\leq j\leq L$, we have $5\leq 5j\leq\frac{5p-5}{2}<\frac{5p-1}{2}$, where $p\nmid 5j$.
Therefore, $|M|=L$, $0\notin\{[5j]_p\mid 1\leq j\leq L\}$ and $[5i]_p\neq[5j]_p$ for any $1\leq i<j\leq L.$
These verify the hypotheses of Lemma~\ref{3.3} with $q=5$, $\alpha=1$, $N=5p$ and the prescribed set $M$, and the set $\Lambda_z$ defined above.
It gives a directed base path $P$ of length $p$ such that $M\subseteq \partial P\subseteq (M\cup \bigcup_{z=1}^{p-1}\Lambda_z)\subseteq T'.$
The path $Q$ satisfies $\partial Q\subseteq (C\cup \{p,2p\})$ and $\{p,2p\}\subseteq \partial Q.$
Consequently, $\partial P\cap \partial Q=\emptyset$ and $D(T_{5p})=\{p,2p\}\cup M\subseteq \partial P\cup \partial Q\subseteq T_{5p}$.
Thus $\{P,Q\}$ is a directed sufficient set.

It remains to consider the cases $p=7$. In $R_{35}$, take $Q=(x_0,x_1,\cdots,x_5)=(0,14,21,23,$\\$27,30)$ and $P=(y_0,y_1,\cdots,y_7)=(0,13,30,1,12,17,32,7).$
Then $\{[x_i]_5\mid 0\leq i< 5\}=\ZZ_5$ and $\{[y_i]_7\mid 0\leq i< 7\}=\ZZ_7$.
Their difference sets are $\partial Q=\{14,7,2,4,3\}$ and $\partial P=\{13,17,6,11,5,15,10\}.$
Thus $|\partial Q|=5$, $|\partial P|=7$ and $\partial P\cup \partial Q\subseteq T_{35}.$
Therefore, $P,Q$ are directed base paths. Moreover, $\partial P\cap \partial Q=\emptyset$ and $D(T_{35})\subseteq \partial P\cup \partial Q.$
This gives a directed sufficient set. Then $R_{5p}$ has a cyclic Hamilton cycle decomposition, by Proposition~\ref{t}.
\end{proof}

\subsection{The case $R_{3p}$}\mbox{}\par\noindent

For $R_{3p}$, we have $\{a\in T_{3p}\mid a\equiv \ell\pmod p\}=\{\ell\}$ for any $\frac{p+1}{2}\leq \ell\leq p-1.$
 We will use Lemma~\ref{1.2} with $r=p$ and $1\leq \rho_1,\rho_2\leq\frac{p-1}{2}.$
\begin{theorem}\label{3psmall}
Let $p>3$ be a prime. Suppose that $\epsilon$ is a primitive root modulo $p$
 satisfying $2\leq \epsilon\leq p-1 .$
If $p>12\epsilon^2$,
then $R_{3p}$ has a cyclic Hamilton cycle decomposition.
\end{theorem}
\begin{proof}
Let $L=\frac{p-1}{2}$, $T=T_{3p}$, $M=\{3l\mid 1\leq l\leq L\}$ and $A=\{[3l]_p\mid 1\leq l\leq L\}.$
Then $D(T)=M\cup \{p\}$.
Let $\beta=[p]_3\in\{1,2\}$ and $C=\{\beta,\beta+3\}$.  We construct two directed base path $Q$ and $P$, of length $3$ and $p$, respectively, such that $\partial Q=\{p\}\cup C$, $M\subseteq \partial P$ and $\partial Q\cap \partial P=\emptyset.$
\vskip 3mm
Step 1: Construct $Q$
\vskip 3mm
Define
$Q=(0,p,p+\beta,p+2\beta+3)$. Then the ordered difference sequence of $Q$ is $\Delta(Q)=(p,\beta,\beta+3)$
has three distinct entries in $T$. Since $p>48$, we have $(0,[p]_3,[p+\beta]_3)=(0,[\beta]_3,[2\beta]_3)$
and $(p+2\beta+3,3p)=3$.
 Thus $Q$ is a directed base path and $\partial Q=\{p\}\cup C.$

\vskip 3mm
Step 2: Use Lemma~\ref{1.2} to obtain a sequence modulo $p$.
\vskip 3mm
We will use Lemma~\ref{1.2} to obtain the partial sums required by Lemma~\ref{1.1}.
For some integer $y\in\{1,2,\cdots,p-1\}$, let $z=[-\epsilon y]_p$ and $x=[(1-\epsilon)y]_p$.
Apply Lemma~\ref{1.2} with $r=p$, $\delta=\epsilon$ and $\eta=y$, gives
$$(\rho_1,\rho_2,\cdots,\rho_p)=(y,z,[x\epsilon]_p,[x\epsilon^2]_p,\cdots,[x\epsilon^{p-2}]_p).$$
For $s_0=0$, $s_j=[\sum_{i=1}^j\rho_i]_p$, where $1\leq j\leq p$,
 we have $\{s_0,s_1,\cdots,s_{p-1}\}=\ZZ_p$ and $s_p=0$.
The same lemma gives $\{\rho_3,\rho_4,\cdots,\rho_p\}=\ZZ_p^\times\setminus\{x\}$,
$\rho_i\neq\rho_j$ $(3\leq i<j\leq p)$, $y\neq z$ and $\{y,z\}\subseteq \{\rho_3,\rho_4,\cdots,\rho_p\}$.
These conclusions hold for every $y\in\{1,2,\cdots,p-1\}.$

\vskip 3mm
Step 3: Choose $y$ so that $M\subseteq \partial P$ and $\partial P\cap \partial Q=\emptyset.$
\vskip 3mm
To use Lemma~\ref{1.1}, we will choose distinct $d_1,d_2,\cdots,d_p\in T$ satisfying $\Delta(P)=(d_1,d_2,\cdots,d_p)$ and $d_i\equiv \rho_i\pmod p$, where $1\leq i\leq p$.
To obtain a sufficient set together with $Q$, we also require $M\subseteq T\setminus \partial Q$.
The condition $x\notin A$ is needed for the inclusion of $M$. Indeed, by Step 2, every such choice of $d_1,\cdots,d_p$ satisfies $[d_i]_p=\rho_i\neq x$, where $1\leq i\leq p.$
If $x\in A$, there is an element $m\in M$ satisfying $[m]_p=x$. Then $m\neq d_i$ for any $1\leq i\leq p$, so $M\not\subseteq \partial P.$

We must also choose two distinct differences for each of the repeated value $y,z$. For $1\leq r\leq p-1$, define
$$\begin{array}{l}
\Lambda_r=\{a\in T\mid a\equiv r\pmod p\}
=\left\{
                                            \begin{array}{ll}
                                              \{r,r+p\}, & \hbox{$1\leq r\leq L$;} \\
                                              \{r\}, & \hbox{$L<r\leq p-1$.}
                                            \end{array}
                                          \right.
\end{array}$$
Hence, we require $y,z\leq L$, so that $|\Lambda_y|=|\Lambda_z|=2$, and $y,z\notin C$.
Therefore, we need to choose $y\in\{1,2,\cdots,p-1\}$ satisfying these additional requirements:
$$\begin{array}{lll}
x\notin A,& 1\leq y,z\leq L,& y,z\notin C.
\end{array}$$

 Define $J=\{y'\in\ZZ\mid \frac{p+1}{2\epsilon}\leq y'\leq \frac{p+1}{2\epsilon}+\frac{p}{3\epsilon^2}\}$.
Then $|J|\geq4$ and there exists $k\in\ZZ$ such that $\{k,k+1,k+2\}\subseteq J.$
For $y\in J$, let $z=p-\epsilon y$ and $x=y+z=p-(\epsilon-1)y.$
Since $p>12\epsilon^2$ and $\epsilon\geq2$, we have $y\geq \frac{p+1}{2\epsilon}>6\epsilon\geq 12$, $y\leq \frac{p+1}{4}+\frac{p}{12}<L$,
$8<\frac{p}{3}-\frac{1}{2}\leq L-\frac{p}{3\epsilon}\leq z\leq L$
and $x-L\geq\frac{p+1}{2\epsilon}-\frac{p(\epsilon-1)}{3\epsilon^2}=\frac{p(\epsilon+2)+3\epsilon}{6\epsilon^2}>0.$
Since $(\epsilon-1)y>1$, we also have $x<p-1$. Thus
\begin{equation}\label{5.2.1}
8<y,z\leq L<x<p-1.
\end{equation}
It remains to choose $y\in J$ with $x\notin A$.
For $L<x<p$, we have $x\in A$ if and only if $3\mid x$.
Since $3j\equiv x\pmod p$ and $1\leq j\leq L$, we have $3j=x$, as $x+p>3L\geq 3j>0>x-p$.
Consequently, $3\mid x$ gives $x=3j$ for some $1\leq j<\frac{p-1}{3}\leq L.$ This implies that $x=3j=[3j]_p\in A$.

If $\epsilon \equiv 1\pmod 3$, then $x\equiv p\not\equiv 0\pmod 3$.
Otherwise,
$3\mid x$ if and only if
$$\left\{
                            \begin{array}{ll}
                             y\equiv -p\pmod 3, & \hbox{$\epsilon \equiv 0\pmod3$;} \\
                             y\equiv p\pmod 3, & \hbox{$\epsilon \equiv 2\pmod3$.}
                            \end{array}
                          \right.
$$
Among three consecutive integers $\{k,k+1,k+2\}\subseteq J$, we therefore choose $y$ with $3\nmid x$. Fix this choice. Then Lemma~\ref{1.2} also gives $y\neq z$.

\vskip 3mm
Step 4: Choose a subset $D_0$ with $M\subseteq D_0\subseteq T\setminus\partial Q$ and $|D_0|=p$.
\vskip 3mm
For each $r\in\{1,2,\cdots,p-1\}$, we choose $|\{i\mid 1\leq i\leq p,\rho_i=r\}|$ elements from $\Lambda_r$, which is defined in Step 3.
Their union $D_0$ must contain $M$ and avoid $\partial Q$.
Since $p>3$ and $0<k-j<p$ for $1\leq j<k\leq L$, we have $3j\not\equiv 3k\pmod p$ for $1\leq j<k\leq L$.
Hence $|\Lambda_r\cap M|=1$ $(r\in A)$ and $|\Lambda_r\cap M|=0$ $(r\notin A)$.

For $r\in C$, we have $r\equiv p\not\equiv 0\pmod 3$ and $r+p\equiv 2p\not\equiv 0\pmod 3$.
So $C\subseteq\{1,\cdots,L\}\setminus A$.
Define $D_0\subseteq T\setminus\{p\}$ by
$$
\begin{array}{l}
D_0\cap \Lambda_r=\left\{
                    \begin{array}{ll}
                      \emptyset, & \hbox{$r=x$;} \\
                      \Lambda_r, & \hbox{$r\in\{y,z\}$;} \\
                      \Lambda_r\cap M, & \hbox{$r\in A\setminus\{y,z\}$;} \\
                      \{r+p\}, & \hbox{$r\in C$;} \\
                      \{r\}, & \hbox{$r\notin A\cup C\cup\{x,y,z\}$,}
                    \end{array}
                  \right.
\end{array}
$$
where $1\leq r\leq p-1$.
Since $x\notin A$, $y,z\leq L$ and $\{y,z\}\cap C=\emptyset$, this gives
\begin{equation}\label{5.2.2}
|D_0|=p,\,\,M\subseteq D_0,\,\,D_0\cap (\{p\}\cup C)=\emptyset.
\end{equation}
For $1\leq r\leq p-1$, the numbers $\mu_r=|D_0\cap \Lambda_r|=|\{i\in\{1,2,\cdots,p\}\mid \rho_i=r\}|$ satisfy
\begin{equation}\label{5.2.3}
\mu_x=0,\,\,\mu_y=\mu_z=2,\,\,\mu_r=1\,\,(r\notin\{x,y,z\}).
\end{equation}
Consequently,
\begin{equation}\label{5.2.4}
\sum_{d'\in D_0}d'\equiv\sum\limits_{1\leq r\leq p-1,r\notin\{x,y,z\}}r+2y+2z\equiv \sum_{r=1}^{p-1}r-x+y+z\equiv 0\pmod p.
\end{equation}

\vskip 3mm
Step 5: Adjust $D_0$, if necessary, to obtain $D$ with $(\sum_{a\in D}a,3p)=p.$ \vskip 3mm
To apply Lemma~\ref{1.1} with $n=3p$, $d=p$ and $c=1$, the sum of the differences must have greatest common divisor $p$ with $3p$.
By Eq~(\ref{5.2.4}), it remains to make this sum nonzero modulo $3$, while keeping all counts modulo $p$.

If $\sum_{d'\in D_0}d'\not\equiv 0\pmod 3$, then let $D=D_0$.
If $\sum_{d\in D_0}d\equiv 0\pmod 3$, then let $r_0=\beta+6\in\{7,8\}$.
Then $r_0\equiv \beta\not\equiv 0\pmod 3$ and $r_0+p\equiv 2\beta\not\equiv0\pmod3$.
Hence, $r_0\notin A$.
By Eq~(\ref{5.2.1}), we have $r_0\leq L$, $r_0\notin\{x,y,z\}\cup C$ and $D_0\cap \Lambda_{r_0}=\{r_0\}$.
Define $$D=(D_0\setminus\{r_0\})\cup\{r_0+p\}.$$
Then $\sum_{a\in D}a=\sum_{d'\in D_0}d'+p\equiv p\not\equiv 0\pmod 3$.
This replacement preserve Eq~(2-4).
In either case,
\begin{equation}\label{5.2.5}
W:=\sum_{a\in D}a\equiv 0\pmod p,\,\,W\not\equiv0\pmod 3
\end{equation}
\vskip 3mm
Step 6: Apply Lemma~\ref{1.1} and get the sufficient set.
\vskip 3mm
We now order the elements of $D$ to match the sequence from Lemma~\ref{1.2}. By Eq~\ref{5.2.3} and Step 5, we have $|\{i\in\{1,2,\cdots,p\}\mid \rho_i=r\}|=|D_0\cap \Lambda_r|$ for $1\leq r\leq p-1$.
Therefore, we can order $D=\{d_1,d_2,\cdots,d_p\}$ so that $d_i\equiv\rho_i\pmod p$ $(1\leq i\leq p)$ and $d_i\neq d_j$ for $1\leq i<j\leq p$.

Define $v_0=0$, $v_j=[\sum_{i=1}^jd_i]_{3p}$ $(1\leq j\leq p)$. The partial sums in Step 2 satisfy the hypotheses of Lemma~\ref{1.1}, and Eq~(\ref{5.2.5}) gives $(\sum_{i=1}^pd_i,3p)=p.$
Thus, Lemma~\ref{1.1} with $n=3p$, $d=p$ and $c=1$, shows that $P=(v_0,v_1,\cdots,v_p)$ is a directed base path with $\partial P=D$. The choices in Steps 4 and 5 also give $\partial P\cap \partial Q=\emptyset$ and $D(T)=M\cup\{p\}\subseteq \partial P\cup\partial Q$.
Thus $\{ P,Q\}$ is a directed sufficient set. Then $R_{3p}$ has a cyclic Hamilton cycle decomposition, by Proposition~\ref{t}, for $p>12\epsilon^2.$
\end{proof}

\begin{cor}
For all sufficiently large primes $p$, the tournament $R_{3p}$ has a cyclic Hamilton cycle decomposition.
\end{cor}
\begin{proof}
Let $\epsilon(p)$ be the least positive root modulo $p$. Apply Theorem 1 in \cite{McGown} with parameter $r=2$, we have $\epsilon(p)<4\times 2^{2\omega(p-1)}p^{\frac{3}{8}}$, if $p\geq 10^{56}$, where $\omega(p-1)$ counts the distinct prime divisors of $p-1$.
Let $\ell$ denote a prime divisor of $p-1$ such that $\ell\geq 16^8$. Let $\omega_0$ denote the number of prime divisors of $p-1$, which is smaller than $16^8$ and let $B:=16^{\omega_0}$.
Then, $\ell^{\frac{1}{8}}\geq 16$ and $\frac{\epsilon(p)^2}{p}<16\times 16^{\omega(p-1)}p^{\frac{-1}{4}}\leq 16\times B\times (p-1)^\frac{1}{8}\times p^{\frac{-1}{4}}\leq16B p^{\frac{-1}{8}}$.
Therefore, for all sufficiently large primes we have $p>12\epsilon(p)^2$, by Theorem~\ref{3psmall}.
\end{proof}

\section{The case $R_{pq^\alpha}$}
Let $p,q$ be odd primes and let $\alpha\geq2$ be an integer. Throughout this section, assume that $q\geq3$ and $p\geq28q^\alpha+1$.
Let
$$
\begin{array}{lll}
t=q^{\alpha-1},&\nu=t(q-1),&u=\frac{t-1}{2},\\
L=\frac{p-1}{2},&N=pq^\alpha,&T=T_N=\{1,2,\cdots,\frac{N-1}{2}\}.
\end{array}$$
Our goal is to construct a valid family $\mathcal F$ of directed base paths with $D(T)\subseteq \partial \mathcal F$, where $\partial\mathcal F:=\bigcup_{P\in \mathcal F}\partial P.$
Here $D(T)=p\{1,2,\cdots,\frac{q^\alpha-1}{2}\}\cup\{q\ell\mid 1\leq \ell\leq\frac{pt-1}{2},p\nmid \ell\}.$
We first use Lemma~\ref{1.1} to construct two directed base paths $Q_1,Q_2$ of length $q^\alpha$ whose difference sets contain every multiple of $p$ in $T$ in Lemma~\ref{Q12}.
Next, using Lemmas~\ref{1.1} and~\ref{1.2}, we construct a family $\mathcal A$ of paths of length $p$ whose difference set contain all $q\ell$ with $L<\ell\leq\frac{pt-1}{2}$ and $p\nmid \ell$, in Lemma~\ref{mathcalA}. Finally, we construct a path $P_0$ containing the remaining nonunit differences. For $q\geq5$, we use Lemma~\ref{3.3}. For $q=3$, we choose the parameters of $\mathcal A$ together with the differences of $P_0$, and apply Lemmas \ref{1.1} and \ref{1.2}. We check that these paths have pairwise disjoint difference sets before applying Proposition~\ref{t}.

\begin{lem}\label{Q12}
Under the assumptions and notations of this section,
there are directed base paths $Q_1,Q_2$ of length $q^\alpha$ such that $\partial Q_1\cap \partial Q_2=\emptyset,$
$D(\partial Q_1)\cup D(\partial Q_2)=\{p,2p,\cdots,\frac{q^\alpha-1}{2}p\}\cup E$ with $E\subseteq \{q,2q,\cdots,14q^\alpha-q\}$ and
$U(\partial Q_1)\cup U(\partial Q_2)\subseteq \{ 1,2,\cdots,$\\$14q^\alpha-1\}.$
\end{lem}
\begin{proof}
We will apply Lemma~\ref{1.1} with $n=N$, $d=q^{\alpha}$ and $c=p$. We first construct two sequences whose partial sums satisfy its conditions, and then choose the entries of $\Delta(Q_1)$ and $\Delta(Q_2)$ to obtain disjoint difference sets, as desired.

Let $h$ be a primitive root modulo $q^\alpha$. Since $h\not\equiv 1\pmod q$, the congruence $\eta(1-h^{-1})\equiv -1\pmod{q^\alpha}$ has a solution $\eta\in\ZZ_{q^\alpha}^\times$.
Define $v_i=[\eta h^{i-1}]_{q^\alpha}$, where $1\leq i\leq \nu$. Then $\{v_1,v_2,\cdots,v_{\nu}\}=\ZZ_{q^\alpha}^\times$.
Also, $v_{i}-v_{i-1}\equiv \eta(h-1)h^{i-2}\pmod{q^\alpha}$ for every $2\leq i\leq \nu.$ The multiplier $\eta(h-1)$ is a unit modulo $q^\alpha.$ The only omitted power of $h$ is $h^{\nu-1}$, and $\eta(h-1)h^{\nu-1}\equiv\eta(1-h^{-1})\equiv-1\pmod{q^\alpha}.$
Hence
\begin{equation}\label{dif}
\{[v_i-v_{i-1}]_{q^\alpha}\mid 2\leq i\leq \nu\}=\ZZ_{q^\alpha}^\times\setminus\{q^\alpha-1\}.
\end{equation}
Define two sequences $A=(a_0,a_1,\cdots,a_{q^\alpha})$
and $B=(b_0,b_1,\cdots,b_{q^\alpha})$
by $a_0=b_0=0$, $a_i=b_i=v_i$, $a_{\nu+2j-1}=jq$, $a_{\nu+2j}=(t-j)q$, $b_{\nu+2j-1}=(t-j)q$, $b_{\nu+2j}=jq$ and $a_{q^\alpha}=b_{q^\alpha}=q^\alpha,$
where $1\leq i\leq \nu$ and $1\leq j\leq u$.
Both sequences satisfy \begin{equation}\label{ab}
\{[a_i]_{q^\alpha}\mid 0\leq i<q^\alpha\}=\{[b_i]_{q^\alpha}\mid 0\leq i<q^\alpha\}=\ZZ_{q^\alpha}.
\end{equation}
Define $e_i=a_i-a_{i-1}$ and $f_i=b_i-b_{i-1}$, where $1\leq i\leq q^\alpha.$ Their partial sums are $a_j$ and $b_j$, respectively, and both total sums equal $q^\alpha$. Thus, by Eq~(\ref{ab}), the partial sums satisfy the conditions in Lemma~\ref{1.1}.
Moreover, for $1\leq i\leq q^\alpha$, we have $a_i\not\equiv a_{i-1}\pmod{q^\alpha}$ and
$b_i\not\equiv b_{i-1}\pmod{q^\alpha}$. Hence, $e_i\not\equiv0\pmod{q^\alpha}$
and $f_i\not\equiv0\pmod{q^\alpha}$ for every $1\leq i\leq q^\alpha.$

We now choose integers $\lambda_i^{(1)}$ and $\lambda_i^{(2)}$ congruence to $pe_i$ and $pf_i$ modulo $q^\alpha$, respectively.
These will be the entries of $\Delta(Q_1)$ and $\Delta(Q_2)$. We keep certain entries as multiplies of $p$ to obtain $p\{1,2,\cdots,\frac{q^\alpha-1}{2}\}\subseteq \partial Q_1\cup\partial Q_2.$
All other entries will lie in $\{1,2,\cdots,14q^\alpha-1\}.$
For an integer $z$, define $R(z):=[pz]_{q^\alpha}$.
For $r\in\{1,2,\cdots,q^\alpha-1\}$ with $q\nmid r$, define
$$\Psi(r)=\left\{
            \begin{array}{ll}
              pr, & \hbox{$1\leq r\leq\frac{q^\alpha-1}{2}$;} \\
              R(r), & \hbox{$\frac{q^\alpha-1}{2}<r\leq q^\alpha-1$.}
            \end{array}
          \right.
$$
Choose  $\lambda_i^{(1)}$ and $\lambda_i^{(2)}$ by the table below, where $z=e_i$ in the second column and $z=f_i$ in the third column.
$$
\begin{array}{|l|l|l|}
\hline
\text{Position or condition} & \lambda_i^{(1)} (z=e_i) & \lambda_i^{(2)} (z=f_i)\\
\hline
i=1 & R(z)+q^\alpha & R(z)+7q^\alpha\\
\hline
2\leq i\leq \nu & \Psi([z]_{q^\alpha}) & R(z)+8q^\alpha\\
\hline
i=\nu+1 & R(z)+2q^\alpha & R(z)+9q^\alpha\\
\hline
\nu+2\leq i\leq q^\alpha-1,\ 0<z\leq uq & pz & pz\\
\hline
\nu+2\leq i\leq q^\alpha-1,\ z>uq & R(z)+3q^\alpha & R(z)+10q^\alpha\\
\hline
\nu+2\leq i\leq q^\alpha-1,\ z<0 & R(z)+4q^\alpha & R(z)+11q^\alpha\\
\hline
i=q^\alpha & R(uq)+\gamma_1q^\alpha & R((u+1)q)+\gamma_2q^\alpha\\
\hline
\end{array}
$$
Here, $\gamma_1\in\{5,6\}$ and $\gamma_2\in\{12,13\}$.
The last row uses $e_{q^\alpha}=uq$ and $f_{q^\alpha}=(u+1)q$.
Consequently, every row satisfy $\lambda_i^{(1)}\equiv pe_i\pmod{q^\alpha}$ and
$\lambda_i^{(2)}\equiv pf_i\pmod{q^\alpha}$, where $1\leq i\leq q^\alpha.$
These congruences and the total sums of $e_1,e_2,\cdots,e_{q^\alpha}$ and
$f_1,f_2,\cdots,f_{q^\alpha}$ give
$\sum_{i=1}^{q^\alpha}\lambda_i^{(1)}\equiv p(a_{q^\alpha}-a_0)\equiv0\pmod{q^\alpha}$
and
$\sum_{i=1}^{q^\alpha}\lambda_i^{(2)}\equiv p(b_{q^\alpha}-b_0)\equiv0\pmod{q^\alpha}.$

To apply Lemma~\ref{1.1}, we need $(\sum_{i=1}^{q^\alpha}\lambda_i^{(s)},N)=q^\alpha$ for $s=1,2$.
Since $N=pq^\alpha$ and both sums are divisible by $q^\alpha$, it remains to choose $\gamma_1,\gamma_2$ so that neither sum is divisible by $p$.
First set $\gamma_1=5$. If this gives $\sum_{i=1}^{q^\alpha}\lambda_i^{(1)}\equiv 0\pmod p$, change $\gamma_1$ to $6$. Only the last term $\lambda_{q^\alpha}^{(1)}$ changes, and its increase is $(R(uq)+6q^\alpha)-(R(uq)+5q^\alpha)=q^\alpha\not\equiv0\pmod p$.
Thus the first sum is nonzero modulo $p$ after this change. If it was already nonzero, keep $\gamma_1=5$.
Similarly, choose $\gamma_2\in\{12,13\}$ so that $\sum_{i=1}^{q^\alpha}\lambda_i^{(2)}\not\equiv 0\pmod p$. Consequently,
\begin{equation}\label{lambda-12}
\sum\limits_{i=1}^{q^\alpha}\lambda_i^{(1)}\not\equiv0\pmod p\quad\sum\limits_{i=1}^{q^\alpha}\lambda_i^{(2)}\not\equiv0\pmod p
\end{equation}
Fix these choices. Then $(\sum_{i=1}^{q^\alpha}\lambda_i^{(s)},N)=q^\alpha$ for $s=1,2$.

One may check that $|\{\lambda_i^{(s)}\mid 1\leq i\leq q^\alpha\}|=q^\alpha$ and $\{\lambda_i^{(1)}\mid 1\leq i\leq q^\alpha\}\cap\{\lambda_i^{(2)}\mid 1\leq i\leq q^\alpha\}=\emptyset,$ where $s=1,2$.
Finally, $14q^\alpha<p<\frac{pq^\alpha-1}{2}$ and $\frac{p(q^\alpha-1)}{2}<\frac{pq^\alpha-1}{2}.$
The two bounds apply to the small entries and the multiples of $p$, respectively. Therefore, $\lambda_i^{(s)}\in T$ for $1\leq i\leq q^\alpha$ and $s=1,2.$
All conditions of Lemma~\ref{1.1} have now been verified. For $s=1,2$, define $x_0^{(s)}=0,$ $x_j^{(s)}=[\sum_{i=1}^j\lambda_i^{(s)}]_N$ and $Q_s=(x_0^{(s)},x_1^{(s)},\cdots,x_{q^\alpha}^{(s)}),$
where $1\leq j\leq q^\alpha.$
Apply Lemma~\ref{1.1} with $n=N$, $d=q^\alpha$, $c=p$, and the sequence $e_1,\cdots,e_{q^\alpha}$ and
$f_1,\cdots,f_{q^\alpha}$. It follows that $Q_1,Q_2$ are directed base path with $\partial Q_s=\{\lambda_i^{(s)}\mid 1\leq i\leq q^\alpha\}$, where $s=1,2$.
Since all $2q^\alpha$ chosen integers are distinct, $\partial Q_1\cap \partial Q_2=\emptyset.$

By the construction, the multiplies of $p$ in $\partial Q_1\cup\partial Q_2$ are exactly $p\{1,2,\cdots,\frac{q^\alpha-1}{2}\}.$
For every $\lambda\in(\partial Q_1\cup\partial Q_2)\setminus p\ZZ$, the table gives $0<\lambda<14q^\alpha<p$.
Since $N=pq^\alpha$ and $p\nmid \lambda$, such a $\lambda$ is a nonunit modulo $N$ if and only if $q\mid \lambda$. Define $E=(\partial Q_1\cup\partial Q_2)\cap q\ZZ\cap\{1,2,\cdots,14q^\alpha-1\}.$
Then $E\subseteq \{q,2q,\cdots,14q^\alpha-q\}$. This completes this proof.
\end{proof}

For a family $\mathcal{A}$ of directed base paths, define $\partial\mathcal A:=\cup_{P\in\mathcal{A}}\partial P.$

\begin{lem}\label{mathcalA}
Under the assumptions and notations of this section,
there is a valid family $\mathcal{A}=\{P_{1,k+1},P_{2,k+1}\mid 0\leq k\leq u-1\}$ of directed base paths of length $p$ such that $D(\partial \mathcal A)=\{ql\mid L+1\leq l\leq\frac{pt-1}{2}, p\nmid l\},$
and for $0\leq k\leq u-1$, $U(\partial P_{1,k+1})\cup U(\partial P_{2,k+1})\subseteq \{p+1+kpq,\cdots,4p-1+kpq\}.$
The paths $P_{1,1}$ and $P_{2,1}$ also satisfy $|\{w\in U(\partial P_{1,1})\cup U(\partial P_{2,1})\mid w\equiv r\pmod p\}|\leq 2$, where $r\in\ZZ_p^\times.$
\end{lem}
\begin{proof}
We first use Lemma~\ref{1.2} to obtain two sequences modulo $p$. We choose distinct integers corresponding to their entries, and then apply Lemma~\ref{1.1} with $n=N$, $d=p$ and $c=q$. Finally, we add $kpq$ to each integer, for $0\leq k\leq u-1$, to construct the whole family.

\vskip 3mm
Step 1: Use Lemma~\ref{1.2} to construct two sequences $\sigma_1$ and $\sigma_2$ of length $p$.
\vskip 3mm
We write the two sequences as $\sigma_1=(\sigma_{1,1},\sigma_{1,2},\cdots,\sigma_{1,p})$ and $\sigma_2=(\sigma_{2,1},\sigma_{2,2},\cdots,\sigma_{2,p})$.
Define $I_{-}=\{1,2,\cdots,L\}$ and $I_{+}=\{L+1,L+2,\cdots,p-1\}.$
Fix a prime root $\epsilon$ modulo $p$.
Choose
 $x_1\in I_{+}$ and $x_2\in I_{-}\setminus\{[-\epsilon x_1]_p,[-\epsilon^{-1}x_1]_p\}.$
This is possible since $|I_{-}|=L>2$. Let $y_i=[(1-\epsilon)^{-1}x_i]_p$ and $z_i=[-\epsilon y_i]_p$, where $i=1,2$.
Apply Lemma~\ref{1.2} with $r=p$, $\delta=\epsilon$ and $\eta=y_i$, for each $i\in\{1,2\}$. It gives
$$\sigma_i=(y_i,z_i,[x_i\epsilon]_p,[x_i\epsilon^2]_p,\cdots,[x_i\epsilon^{p-2}]_p),$$
where $i=1,2$.
For $i=1,2$, we have $\{0\}\cup\{[\sum_{j=1}^h\sigma_{i,j}]_p\mid 1\leq h<p\}=\ZZ_p$ and $[\sum_{j=1}^p\sigma_{i,j}]_p=0.$
Lemma~\ref{1.2} also gives $\sigma_{i,j}\neq\sigma_{i,h}$ for $3\leq j<h\leq p$, $y_i\neq z_i$ and $\{y_i,z_i\}\subseteq\{\sigma_{i,j}\mid 3\leq j\leq p\},$ where $i=1,2.$
Since $\epsilon\not\equiv -1\pmod p$ and $x_1\neq x_2$,  we have $y_1\neq y_2$ and $z_1\neq z_2$.
The choice of $x_2$ also gives $y_2\neq z_1$ and $z_2\neq y_1.$
Hence, $F=\{y_1,z_1,y_2,z_2\}$ with $|F|=4$.
Since $x_1\in I_+$ and $x_2\in I_-$, Lemma~\ref{1.2} gives $I_{-}\subseteq \{\sigma_{1,j}\mid 3\leq j\leq p\}=\ZZ_p^\times\setminus\{x_1\}$, $I_{+}\subseteq \{\sigma_{2,j}\mid 3\leq j\leq p\}=\ZZ_p^\times\setminus\{x_2\}$.
These are the properties needed below.
\vskip 3mm
Step 2: Choose two sequences of integers.
\vskip 3mm
We will choose two sequences of integers,
$$
\begin{array}{l}
(\lambda_{i,1},\lambda_{i,2},\cdots,\lambda_{i,p}) \quad(i=1,2),
\end{array}$$
whose $2p$ entries are all distinct and satisfy $[\lambda_{i,j}]_p=[q\sigma_{i,j}]_p$,
where $i=1,2$ and $1\leq j\leq p$.

For $3\leq j\leq p$, first define
\begin{equation}\label{l12}
\left\{
  \begin{array}{ll}
    \lambda_{1,j}=q(p+r), & \hbox{if $\sigma_{1,j}=r\in I_{-}$;} \\
    \lambda_{2,j}=qr, & \hbox{if $\sigma_{2,j}=r\in I_{+}$.}
  \end{array}
\right.
\end{equation}
By Step 1, each of these integers is used once. Their two sets are $\{q(p+r)\mid 1\leq r\leq L\}$ and $\{qr\mid L+1\leq r\leq p-1\},$
 which are disjoint.
 For each $r\in\{1,2,\cdots,p-1\}$, Lemma~\ref{1.2} and the set $F$ give
$|\{(i,j)\mid 1\leq i\leq 2,1\leq j\leq p,\sigma_{i,j}=r\}|\leq 3$.
For each $r\in\{1,2,\cdots,p-1\}$, exactly one value $\lambda_{i,j}$ with $\sigma_{i,j}=r$ has been defined in
 Eq~(\ref{l12}). Thus, at most two values $\lambda_{i,j}$ with $\sigma_{i,j}=r$ still need to be chosen.

For each $r\in\{1,2,\cdots,p-1\}$, define
$a_r=[qr]_p$ and $B_r=\{a_r+p,a_r+2p,a_r+3p\}\setminus q\ZZ$.
Since $p\neq q$ and $q\geq 3$,
$a_r+jp\not\equiv a_r+kp\pmod q$ for $1\leq j<k\leq 3$. Consequently, $|B_r|\geq 3-1=2$
and $(b,N)=1$ for every $b\in B_r$.
For each $r\in\{1,2,\cdots,p-1\}$, consider the values $\lambda_{i,j}$ with $\sigma_{i,j}=r$ that have not been defined in Eq~(\ref{l12}). If there is one such value $\lambda_{i,j}$, choose $\lambda_{i,j}\in B_r$. If there are two such values $\lambda_{i,j}$ and $\lambda_{h,k}$, choose $\lambda_{i,j},\lambda_{h,k}\in B_r$ such that $\lambda_{i,j}\neq\lambda_{h,k}$. These choices are possible since $|B_r|\geq 2$.
 The values defined in Eq~(\ref{l12}) are distinct multiplies of $q$, whereas $B_r\cap q\ZZ=\emptyset.$
For $1\leq r<s\leq p-1$,
we have $a_r\neq a_s$ and $B_r\cap B_s=\emptyset.$
Thus $|\{\lambda_{i,j}\mid 1\leq i\leq 2,1\leq j\leq p\}|=2p,$
and
\begin{equation}\label{lq}
\lambda_{i,j}\equiv q\sigma_{i,j}\pmod p,
\end{equation}
where $i=1,2$ and $1\leq j\leq p.$
\vskip 3mm
Step 3: Adjust $\lambda_{i,1},\lambda_{i,2},\cdots,\lambda_{i,p}$ if necessary, so that $q\nmid \sum_{j=1}^p\lambda_{i,j}$ for $i=1,2.$
\vskip 3mm
The Eq~(\ref{lq}) and Lemma~\ref{1.2} already give $\sum_{j=1}^p\lambda_{i,j}\equiv 0\pmod p$ for $i=1,2$.
For Lemma~\ref{1.1}, we also need the two sums to be nonzero modulo $q$. We will change only values chosen from the sets $B_r$, keeping every value in Eq~(\ref{l12}).

Choose $r_1\in I_{+}\setminus(F\cup \{x_1,x_2\})$ and $r_2\in I_{-}\setminus(F\cup \{x_1,x_2\}).$
These choices exist because $|I_{\pm}\setminus(F\cup\{x_1,x_2\})|\geq L-5>0.$
Both $r_1$ and $r_2$ occur exactly once in each of $\sigma_1$ and $\sigma_2$, at an index between $3$ and $p$. Let $j_1,j_2\in\{3,4,\cdots,p\}$ be defined by $\sigma_{1,j_1}=r_1$ and $\sigma_{2,j_2}=r_2$.
By Eq~(\ref{l12}), we have $\lambda_{i,j_i}\in B_{r_i}$ for $i=1,2$ and $\lambda_{i,j_i}$ is the only chosen element of $B_{r_i}$ among all $2p$ values.
By the congruences checked in Step 2, the distinct elements $w_i,\lambda_{i,j_i}\in B_{r_i}$ satisfy $w_i\not\equiv \lambda_{i,j_i}\pmod q$. Thus,
 $w_i+\sum_{j\neq j_i}\lambda_{i,j}\equiv w_i-\lambda_{i,j_i}\not\equiv 0\pmod q$, if $\sum_{j=1}^p\lambda_{i,j}\equiv0\pmod q$.
 Replace $\lambda_{i,j_i}$ by $w_i$, if $\sum_{j=1}^p\lambda_{i,j}\equiv0\pmod q$. This preserves Eq~(\ref{l12}), Eq~(\ref{lq})
 and the distinctness of all $2p$ integers.
 Since $r_1\neq r_2$, the two changes are independent. After these changes, if needed, define
\begin{equation}\label{W}
W_i:=\sum\limits_{j=1}^p\lambda_{i,j}\not\equiv 0\pmod q\quad (i=1,2).
\end{equation}
Thus $p\mid W_i$, $q\nmid W_i$ and $(W_i,N)=p$ for $i=1,2.$

\vskip 3mm
Step 4: Apply Lemma~\ref{1.1} to construct all paths in $\mathcal{A}$.
\vskip 3mm
Let $i\in\{1,2\}$ and $0\leq k\leq u-1$. We apply Lemma~\ref{1.1} to the sequence $(\lambda_{i,1}+kpq,\lambda_{i,2}+kpq,\cdots,\lambda_{i,p}+kpq).$
First, we check that every entry belongs to $T$. For the values in Eq~(\ref{l12}),
$0<\lambda_{i,j}+kpq\leq q(up+L)=\frac{pq^\alpha-q}{2}<\frac{pq^\alpha-1}{2}.$
For the values chosen from the sets $B_r$,
$0<\lambda_{i,j}+kpq\leq 4p-1+(u-1)pq=\frac{pq^\alpha+(8-3q)p-2}{2}<\frac{pq^\alpha-1}{2}$.
By Steps 2 and 3, we have $\lambda_{i,j}+kpq\equiv q\sigma_{i,j}\pmod p$ for $1\leq j\leq p$
and
$|\{\lambda_{i,j}+kpq\mid 1\leq j\leq p\}|=p.$
Also, we have
$\sum_{j=1}^p(\lambda_{i,j}+kpq)=W_i+kp^2q$,
$p\mid W_i+kp^2q$
and $W_i+kp^2q\equiv W_i\not\equiv0\pmod q.$
Thus $(W_i+kp^2q, N)=p$.
By Step 1, the partial sums of $\sigma_i$ satisfy the conditions in Lemma~\ref{1.1}. Apply Lemma~\ref{1.1} with $n=N$, $d=p$, $c=q$ and $(\rho_1,\rho_2,\cdots,\rho_p)=\sigma_i$,
we obtain the directed base path of length $p$,
$$\begin{array}{ll}
P_{i,k+1}=&(0,[\lambda_{i,1}+kpq]_N,[\lambda_{i,1}+\lambda_{i,2}+2kpq]_N,[\lambda_{i,1}+\lambda_{i,2}+\lambda_{i,3}+3kpq]_N,\\
&\cdots,[\lambda_{i,1}+\cdots+\lambda_{i,p-1}+(p-1)kpq]_N,[W_i+kp^2q]_N).
\end{array}$$
In particular, $\partial P_{i,k+1}=\{\lambda_{i,j}+kpq\mid 1\leq j\leq p\}.$
Take $k=0$, gives $\partial P_{i,1}=\{\lambda_{i,j}\mid 1\leq j\leq p\}$ for $i=1,2$.
All $2p$ integers chosen in Steps 2 and 3 are distinct, so $\partial P_{1,1}\cap \partial P_{2,1}=\emptyset.$
By Step 2, $a_r=[qr]_p$. Since $\{a_r\mid 1\leq r\leq p-1\}=\{1,2,\cdots,p-1\}$, we have
$|\{w\in U(\partial P_{1,1})\cup U(\partial P_{2,1})\mid w\equiv r\pmod p\}|\leq 2$, where $r\in\ZZ_p^\times.$

\vskip 3mm
Step 5: Check the difference sets and prove that $\mathcal A$ is valid.
\vskip 3mm
For $i=1,2$, $1\leq j\leq p$ and $0\leq k\leq u-1$, we have $\lambda_{i,j}+kpq\equiv\lambda_{i,j}\pmod p$ and
 $\lambda_{i,j}+kpq\equiv\lambda_{i,j}\pmod q$.
Thus an element chosen from $B_r$ remains a unit, and a value in Eq~(\ref{l12}) remains divisible by $q$ but not by $p$. Therefore,
$D(\partial P_{1,k+1})=\{q((k+1)p+j)\mid 1\leq j\leq L\}$
and
$D(\partial P_{2,k+1})=\{q(kp+j)\mid L+1\leq j\leq p-1\}$, where $0\leq k\leq u-1$.
All the sets in the above two equations are pairwise disjoint, and  $D(\partial \mathcal A)=\bigcup_{k=0}^{u-1}(q\{kp+L+1,\cdots,kp+p-1\}\cup q\{(k+1)p+1,\cdots,(k+1)p+L\})
=\{q\ell\mid L+1\leq \ell\leq up+L, p\nmid \ell\}$, where $up+L=\frac{pt-1}{2}.$
The unit differences satisfy
$U(\partial P_{1,k+1})\cup U(\partial P_{2,k+1})\subseteq \{p+1+kpq,\cdots,4p-1+kpq\}$.
These intervals are disjoint for distinct $k$,
because $4p-1+kpq<p+1+(k+1)pq$ for any $0\leq k<u-1$.
For each fixed $k$, Step 4 gives
$\partial P_{i,k+1}=\{a+kpq\mid a\in\partial P_{i,1}\}$ for $i=1,2$.
Moreover, we have $\partial P_{1,k+1}\cap \partial P_{2,k+1}=\emptyset.$
Hence all unit difference sets are pairwise disjoint, as are all nonunit difference sets. Therefore, $\mathcal A$ is valid.
This completes this proof.

\end{proof}

In the following, we construct the remaining base path.

Take $Q_1,Q_2,E$ from Lemma~\ref{Q12} and $\mathcal{A}$ from Lemma~\ref{mathcalA}. Their difference sets satisfy
$U(\partial Q_1)\cup U(\partial Q_2)\subseteq (0,14q^\alpha)$,
$U(\partial \mathcal A)\subseteq (p,\infty),$
$D(\partial Q_1)\cup D(\partial Q_2)=p\{1,2,\cdots,\frac{q^\alpha-1}{2}\}\cup E$,
$p\ZZ\cap \partial \mathcal A=\emptyset$, $E\subseteq (0,14q^\alpha)$ and
$D(\partial \mathcal A)\subseteq [q(L+1),\infty)$.
Since $14q^\alpha<p<q(L+1)$, we obtain
\begin{equation}\label{QQA}
(\partial Q_1\cup\partial Q_2)\cap \partial \mathcal A=\emptyset.
\end{equation}
Also, $E\subseteq (q\ZZ\cap (0,14q^\alpha))$ and $14q^\alpha\leq L$ imply
\begin{equation}\label{E}
E\subseteq \{qj\mid 1\leq j\leq L\}.
\end{equation}
Thus, $D(T)\setminus(\partial Q_1\cup\partial Q_2\cup \partial\mathcal A)=\{qj\mid 1\leq j\leq L\}\setminus E.$
Define
\begin{equation}\label{M0}
M_0=\{qj\mid 1\leq j\leq L\}\setminus E.
\end{equation}
We construct the remaining path in the following two lemmas.

\begin{lem}\label{P5}
Suppose that $q\geq 5$. Let $Q_1,Q_2$ be the paths in Lemma~\ref{Q12}, and let $\mathcal A$ be any family obtained by the construction in Lemma~\ref{mathcalA}. Then there is a directed base path $P_0$ of length $p$ such that
$\partial P_0\cap (\partial Q_1\cup\partial Q_2\cup\partial \mathcal A)=\emptyset$ and
$D(\partial P_0)=M_0$.
\end{lem}
\begin{proof}
We apply Lemma~\ref{3.3} with $N=pq^\alpha$ and $M=M_0$.
We first check the condition on $M_0$ and choose the sets $\Lambda_r$.

We have $M_0\subseteq D(T)$, $|M_0|\leq L$.
Since $p\nmid q$ and $L<p$, we have
$qj\not\equiv 0\pmod p$ for $1\leq j\leq L$
and $qj\not\equiv qk\pmod p$ with $1\leq j<k\leq L$. For any family $\mathcal A$ obtained by the construction in Lemma~\ref{mathcalA}, We also have $M_0\cap p\ZZ=\emptyset$, $M_0\cap E=\emptyset$ and $M_0\cap D(\partial \mathcal A)=\emptyset.$
 For each $r\in\{1,2,\cdots,p-1\},$ we will choose $\Lambda_r\subseteq U(T)$ satisfying $\Lambda_r\cap (\partial Q_1\cup \partial Q_2\cup\partial \mathcal A)=\emptyset.$

Let $P_{1,1}$ and $P_{2,1}$ be the paths constructed in Lemma~\ref{mathcalA} for $k=0$.
Define $U_0=U(\partial P_{1,1})\cup U(\partial P_{2,1})$.
For $r\in\{1,\cdots,p-1\}$, define
\begin{equation}\label{lr}
\Lambda_r=\{p+r,2p+r,\cdots,qp+r\}\setminus(q\ZZ\cup U_0).
\end{equation}
We check that these sets satisfy the remaining conditions of Lemma~\ref{3.3}.
Since $p\neq q$, and by the fact that $|\{w\in U(\partial P_{1,1})\cup U(\partial P_{2,1})\mid w\equiv r\pmod p\}|\leq 2$ $(r\in\ZZ_p^*)$, we have
$|\{j\mid 1\leq j\leq q,q\mid jp+r\}|=1$ and $|\{jp+r\mid 1\leq j\leq q\}\cap U_0|\leq 2$.
Hence, $|\Lambda_r|\geq q-3\geq2$.
For every $\lambda\in\Lambda_r$, we have
$\lambda\equiv r\not\equiv 0\pmod p$ and
$q\nmid \lambda$.
Hence, $(\lambda,N)=1$ and
$p<\lambda\leq (q+1)p-1<\frac{pq^\alpha-1}{2}$,
where $\lambda\in\Lambda_r$.
Thus $\Lambda_r\subseteq U(T)$.

We next check disjointness from the earlier paths.
Recall that $U(\partial Q_1)\cup U(\partial Q_2)\subseteq \{ 1,2,\cdots,14q^\alpha-1\},$ $U(\partial P_{1,k+1})\cup U(\partial P_{2,k+1})\subseteq \{p+1+kpq,\cdots,4p-1+kpq\}$ and
Eq~(\ref{lr}). This implies that
$\Lambda_r\subseteq(p,(q+1)p)$,
$U(\partial Q_1)\cup U(\partial Q_2)\subseteq (0,p)$, $\Lambda_r\cap U_0=\emptyset$
and
$U(\partial P_{1,k+1})\cup U(\partial P_{2,k+1})\subseteq[(q+1)p+1,\infty)$,
where $1\leq k\leq u-1$.
Since $\Lambda_r\subseteq U(T)$, we have
$\Lambda_r\cap (\partial Q_1\cup\partial Q_2\cup\partial \mathcal A)=\emptyset$.

Finally, let $v,w\in\Lambda_r$ with $v\neq w$. Since $\Lambda_r\subseteq \{p+r,2p+r,\cdots,qp+r\}$, define $b=\frac{v-w}{p}\in\ZZ\setminus\{0\}$.
Then
$v-w=bp$, $0<|b|\leq q-1$ and $v\not\equiv w\pmod q$.
Thus, distinct elements of each $\Lambda_r$ also satisfy the condition modulo $q$ in Lemma~\ref{3.3}.

For the prescribed set,
$M_0\subseteq \{qj\mid 1\leq j\leq L\}\subseteq D(T)$, where $|M_0|\leq L.$
Since $p\nmid q$,
$0\notin\{[qj]_p\mid 1\leq j\leq L\}$
and $|\{[qj]_p\mid 1\leq j\leq L\}|=L.$
Together with the fact that $|\Lambda_r|\geq 2$ and the properties of $v,w$ stated above, these verify
the hypotheses of Lemma~\ref{3.3} for $N=pq^\alpha$, $M=M_0$ and the sets $\Lambda_r$.
It gives a directed base path $P_0$ of length $p$ with
$M_0\subseteq \partial P_0\subseteq (M_0\cup \bigcup_{r=1}^{p-1}\Lambda_r).$
Moreover, $M_0\subseteq D(T)$ and $\bigcup_{r=1}^{p-1}\Lambda_r\subseteq U(T).$
Therefore,
$D(\partial P_0)=M_0$.
By Lemma~\ref{mathcalA}, $D(\partial A)=\{q\ell\mid L+1\leq \ell\leq\frac{pt-1}{2},p\nmid \ell\}.$
Combining the fact $D(\partial P_0)=M_0$, we have $M_0\cap p\ZZ=\emptyset$, $M_0\cap E=\emptyset$ and $M_0\cap D(\partial \mathcal A)=\emptyset.$
Finally, we have
$\partial P_0\cap (\partial Q_1\cup\partial Q_2\cup\partial \mathcal A)=\emptyset.$
\end{proof}

\begin{lem}\label{P3}
Suppose that $q=3$. Let $Q_1,Q_2,E$ be as in Lemma~\ref{Q12}, and let $M_0$ be defined by Eq~(\ref{M0}). There is a family $\mathcal A$ obtained by the construction in Lemma~\ref{mathcalA} and a directed base path $P_0$ of length $p$ such that $D(\partial P_0)=M_0$ and $\partial P_0\cap (\partial Q_1\cup\partial Q_2\cup\partial\mathcal A)=\emptyset.$
\end{lem}
\begin{proof}
We choose the parameters in the construction of Lemma~\ref{mathcalA} so that the remaining differences can be used to construct $P_0$.
Let $N=3^\alpha p$, $V=\partial Q_1\cup\partial Q_2$ and $L=\frac{p-1}{2}.$
And retain the notation
$I_-=\{1,2,\cdots,L\}$, $I_+=\{L+1,L+2,\cdots,p-1\}$ and $M_0=\{3r\mid r\in I_-\}\setminus E$.
And we have $D(V)=\{p,2p,3p,\cdots,\frac{3^\alpha-1}{2}p\}\cup E$, where $E\subseteq\{3,6,9,\cdots,14\times3^\alpha-3\}.$

For $1\leq r\leq p-1$, define $a_r=[3r]_p$ and $B_r=\{a_r+p,a_r+2p,a_r+3p\}\setminus 3\ZZ$.
These are the sets used in Lemma~\ref{mathcalA} when $q=3$.
Since $p\neq3$, we have $|B_r|=2$ and $B_r\subseteq U(T)\cap(p,4p)$.
Define $H=\{r\in I_-\mid 3r\in E\}\cup\{r\in I_+\mid a_r\in U(V)\}.$
By Lemma~\ref{Q12}, we have $V=\{p,2p,3p,\cdots,\frac{3^\alpha-1}{2}p\}\cup E\cup U(V)$
and
$|V|=|\partial Q_1|+|\partial Q_2|=2\times 3^\alpha.$
Therefore, $|H|\leq|E|+|U(V)|=\frac{3^{\alpha+1}+1}{2}.$
For $r\in\{1,2,\cdots,p-1\}\setminus H$, define $$b_r=\left\{
         \begin{array}{ll}
           3r, & \hbox{$r\in I_-\setminus H$;} \\
           a_r, & \hbox{$r\in I_+\setminus H$.}
         \end{array}
       \right.
$$
If $r\in I_-\setminus H$, then $b_r=3r\in M_0$. If $r\in I_+$, then $3r=jp+a_r$ for some $j\in\{1,2\}$ and $a_r\equiv -jp\not\equiv0\pmod 3.$ Thus, for $r\in I_+\setminus H$, the integer $b_r=a_r$ is a unit, is smaller than $p$, and does not belong to $V$.

To choose the family $\mathcal A$, fix  a primitive root $\epsilon$ modulo $p$. For $i=1,2$, we will choose $x_i$ and define
$y_i=[(1-\epsilon)^{-1}x_i]_p$ and $z_i=[-\epsilon y_i]_p$.
First choose $x_1\in I_+$ such that $y_1,z_1\notin H.$ Next choose $x_2\in I_-$ such that $y_2,z_2\notin H\cup\{y_1,z_1,x_1\}$ and $x_2\notin\{y_1,z_1\}.$
Both maps $x_i\mapsto y_i$ and $x_i\mapsto z_i$ are bijections on $\ZZ_p^\times$. Hence, at most $2|H|$ values of $x_1$ and at most $2|H|+8$ values of $x_2$ are excluded. The choices exist because $L-2|H|-8\geq 14\times 3^\alpha-(3^{\alpha+1}+1)-8=11\times 3^\alpha-9>0.$
Lemma~\ref{1.2} gives $y_i\neq z_i$ and $x_i\notin\{y_i,z_i\}.$
Consequently,  we have $F=\{y_1,z_1,y_2,z_2\}$, $|F|=4$ and $F\cap (H\cup\{x_1,x_2\})=\emptyset.$
In particular, these choices satisfy the conditions on $x_1,x_2$ in Lemma~\ref{mathcalA}. Use its construction, including its adjustments of the two sums, to obtain $\mathcal A$.
Let $U_0=U(\partial P_{1,1})\cup U(\partial P_{2,1})$ and $C_r:=B_r\setminus U_0.$
In the two sequences of Lemma~\ref{mathcalA}, each $r$ occurs twice, except that $x_1,x_2$ each occur once and the elements of $F$ each occur three times. Exactly one corresponding difference is the prescribed multiple of $3$. Therefore, $$|C_r|=\left\{
             \begin{array}{ll}
               0, & \hbox{$r\in F$;} \\
               2, & \hbox{$r\in\{x_1,x_2\}$;} \\
               1, & \hbox{$r\notin F\cup\{x_1,x_2\}$.}
             \end{array}
           \right.
$$
The adjustments in Lemma~\ref{mathcalA} preserve these counts. Moreover, $C_r\cap(V\cup\partial A)=\emptyset.$
Indeed, $C_r$ consists of units in $(p,4p)$, the units in $V$ are smaller than $p$, and the unit differences in the paths with $k\geq 1$ are greater than $4p$.
For $r\in \{1,2,\cdots,p-1\}\setminus H$, we also have $b_r\in T\setminus(V\cup \partial \mathcal A)$, $b_r\equiv 3r\pmod p$ and $b_r\notin B_r.$
For $r\in I_-\setminus H$,
this follows from $b_r\in M_0$. For $r\in I_+\setminus H$, it follows from $b_r<p$ and the choice of $H$.

We next use Lemma~\ref{1.2} to obtain the sequence for $P_0$. Choose $x_0\in I_+\setminus\{x_1\}$, such that $y_0=[(1-\epsilon)^{-1}x_0]_p$, $z_0=[-\epsilon y_0]_p$ and $y_0,z_0\notin H\cup F\cup\{x_1,x_2\}.$
At most $1+2(|H|+6)=2|H|+13$ values of $x_0$ are excluded. Such an $x_0$ exists because $L-2|H|-13\geq 14\times 3^\alpha-(3^{\alpha+1}+1)-13=11\times3^\alpha-14>0.$
Apply Lemma~\ref{1.2} with $r=p$, $\delta=\epsilon$ and $\eta=y_0$. It gives
$(\rho_1,\rho_2,\cdots,\rho_p)=(y_0,z_0,[x_0\epsilon]_p,\cdots,[x_0\epsilon^{p-2}]_p).$
For $s_0=0,$ $s_j=[\sum_{i=1}^j\rho_i]_p$ with $1\leq j\leq p$, we have $\{s_0,s_1,\cdots,s_{p-1}\}=\ZZ_p$ and $s_p=0.$
The value $x_0$ does not occur, the values $y_0,z_0$ each occur twice, and every other nonzero value occurs once. Since $x_0\in I_+$, every element of $I_-$ occurs.
Also, $x_1$ occurs exactly once.

We now choose distinct integers $d_1,d_2,\cdots,d_p$ with $M_0\subseteq \{d_1,d_2,\cdots,d_p\}$ satisfying $d_i\equiv 3\rho_i\pmod p$ and $d_i\in T\setminus(V\cup\partial\mathcal A)$, where $1\leq i\leq p.$
For each $r\in\{1,2,\cdots,p-1\}\setminus\{H\cup\{x_0,x_1\}\}$, use $b_r$ at one index with $\rho_i=r$.
If $r\in\{y_0,z_0\}$, use an element of $C_r$ at the other index. These repeated values avoid $F\cup \{x_1,x_2\}$, so $|C_r|=1$.
For $r\in H\setminus\{x_0,x_1\}$, there is exactly one index with $\rho_i=r$, and then choose its value $d_i$ from $C_r$. This is possible because $H\cap F=\emptyset.$ At the unique index with $\rho_i=x_1$, choose $d_i$ from $C_{x_1}$, which has two elements.
For each $r\in\{y_0,z_0\}$, the two chosen integers are distinct because $b_r\notin B_r$. For different values of $r$, the chosen integers are incongruent modulo $p$. Thus, $|\{d_1,d_2,d_3,\cdots,d_p\}|=p$.
Every integer $3r$ with $r\in I_-\setminus H$ was chosen as $b_r$, and every other chosen integer is a unit. Therefore, $D(\{d_1,d_2,\cdots,d_p\})=M_0$ and $\{d_1,d_2,\cdots,d_p\}\cap(V\cup \partial \mathcal A)=\emptyset.$

To apply Lemma~\ref{1.1}, we still need $(\sum_{i=1}^pd_i,N)=p.$
Let $W=\sum_{i=1}^p d_i.$ Since $d_i\equiv 3\rho_i\pmod p$ for $1\leq i\leq p,$ Lemma~\ref{1.2} gives $W\equiv 3\sum_{i=1}^p\rho_i\equiv 0\pmod p.$
Let $k$ be the unique index with $\rho_k=x_1$. If $W\equiv0\pmod 3$, replace $d_k$ by the other element $w$ of $C_{x_1}$. Since $C_{x_1}=B_{x_1}$ and $w-d_k\in\{\pm p,\pm 2p\},$ the new sum satisfies
$w+\sum_{i\neq k}d_i\equiv w-d_k\not\equiv 0\pmod 3.$
The replacement keeps the congruence modulo $p$. It also preserves distinctness, since $x_1$ occurs only once. Both choices are unit, so every element of $M_0$ remains unchanged.
After this change, if needed, we have $p\mid \sum_{i=1}^p d_i$, $3\nmid \sum_{i=1}^p d_i$ and $(\sum_{i=1}^p d_i,3^\alpha p)=p.$
Define $v_0=0,$ $v_j=[\sum_{i=1}^jd_i]_N$ $(1\leq j\leq p)$ and $P_0=(v_0,v_1,\cdots,v_p).$
Lemma~\ref{1.1} with $n=N$, $d=p$ and $c=3$, shows that $P_0$ is a directed base path. The construction gives $\partial P_0=\{d_1,d_2,\cdots,d_p\}$, $D(\partial P_0)=M_0$ and $\partial P_0\cap(V\cup \partial\mathcal A)=\emptyset.$
\end{proof}

\begin{theorem}\label{pqa}
Let $\alpha\geq2$ be an integer, and let $p$ and $q$ be primes with $q\geq 3$ and $p\geq 28q^\alpha+1$. Then $R_{pq^\alpha}$ has a cyclic Hamilton cycle of decomposition.
\end{theorem}
\begin{proof}
Let $Q_1,Q_2$ and $E$ be as in in Lemma~\ref{Q12}. If $q\geq5$, choose $\mathcal A$ by Lemma~\ref{mathcalA} and $P_0$ by Lemma~\ref{P5}. If $q=3$, choose $\mathcal A$ and $P_0$ together by Lemma~\ref{P3}. Define $\mathcal F=\mathcal A\cup\{Q_1,Q_2,P_0\}$.
 We check that $\mathcal F$ is valid and that $D(T)\subseteq \partial F$, by Lemmas~\ref{Q12} and~\ref{mathcalA}, Eq~(\ref{QQA}).
For the nonunit differences, Lemmas~\ref{Q12} and~\ref{mathcalA}, Eqs~(\ref{E}) and (\ref{M0}) together with $D(\partial P_0)=M_0$ from Lemma~\ref{P5} or Lemma~\ref{P3}, give $D(T)=p\{1,2,\cdots,\frac{q^\alpha-1}{2}\}\cup E\cup D(\partial A)\cup M_0\subseteq \partial \mathcal F\subseteq T.$
Hence, $\mathcal F$ is sufficient. In particular, $T\setminus \partial \mathcal F\subseteq U(T)$, $\mathcal F\cup\{(0,a)\mid a\in T\setminus \partial \mathcal F\}$ is complete.
This implies that $R_{pq^\alpha}$ has a cyclic Hamilton cycle decomposition, by Proposition~\ref{t}.
\end{proof}

\vskip 3mm
\begin{center}{\large\bf Acknowledgements}\end{center}
\vskip 2mm
This work was supported by the National Natural Science Foundation of China(12301449,\\
12301446), and the
Scientific Innovation Project for Young Scientists in Shandong Provincial Universities(2024KJG014).

\raggedbottom

\end{document}